\documentclass{amsart}

\usepackage{tikz}
\usetikzlibrary{arrows.meta,calc,positioning,patterns,decorations.pathreplacing,angles,quotes}
\usetikzlibrary{arrows.meta,calc}

\definecolor{cgaBlue}{RGB}{35,88,160}
\definecolor{cgaOrange}{RGB}{224,120,38}
\definecolor{cgaGreen}{RGB}{37,138,89}
\definecolor{cgaPurple}{RGB}{115,70,160}
\definecolor{cgaGray}{RGB}{92,99,112}
\usepackage{amsaddr}
\usepackage{a4wide}

\usepackage{url}
\usepackage{graphicx}
\usepackage{subcaption}
\usepackage{xcolor}
\usepackage{listings}
\definecolor{codegreen}{rgb}{0,0.6,0}
\definecolor{codegray}{rgb}{0.5,0.5,0.5}
\definecolor{codepurple}{rgb}{0.58,0,0.82}
\definecolor{backcolour}{rgb}{0.95,0.95,0.92}
\usepackage{hyperref}

\usepackage{tikz}
\usepackage{tikz-3dplot}
\usepackage{braket}

\newtheorem*{thm*}{Theorem}
\newtheorem*{prop*}{Proposition}
\newtheorem*{lemma*}{Lemma}
\newtheorem*{cor*}{Corollary}
\newtheorem*{rem*}{Remark}
\newtheorem*{def*}{Definition}

\usepackage{tikz}
\usepackage{tikz-3dplot}
\usepackage{braket}

\usepackage{amsmath,amssymb}
\usepackage{tikz}
\usetikzlibrary{arrows.meta,calc}

\begin{document}


\title[Efficient trajectory planning of a UR5e  around an obstacle with help of GA]{Efficient trajectory planning of a UR5e manipulator around a single spherical obstacle with help of geometric algebras}

\author{
Martin Appel$^1$, Robert Grepl$^1$,  and Jaroslav Hrdina$^2$}


\address{$^1$ Department of Mechatronics, Institute of Solid Mechanics, Mechatronics and Biomechanics,   Faculty of Mechanical Engineering,  Brno University of Technology, 	Technick\' a 2896/2, 616 69 Brno, Czech Republic}

\address{$^2$  Department of Algebra and Discrete Mathematics,  Institute of Mathematics, Faculty of Mechanical Engineering,  Brno University of Technology, 	Technick\' a 2896/2, 616 69 Brno, Czech Republic }

\email{appel@fme.vutbr.cz ,grepl@fme.vutbr.cz ,hrdina@fme.vutbr.cz}

\begin{abstract}
This paper investigates energy-efficient trajectory planning for a UR manipulator operating in the presence of a single spherical obstacle. The proposed approach focuses on minimizing the energetic demands associated with obstacle avoidance while preserving smooth and collision-free manipulator motion. The obstacle is represented using a simplified spherical model, enabling efficient geometric computations and real-time applicability. To describe spatial relationships and robot kinematics, the method employs Conformal Geometric Algebra (CGA), which provides a unified mathematical framework for representing points, lines, spheres, and transformations in three-dimensional space. By leveraging CGA, collision detection and trajectory modification can be formulated in a compact and computationally efficient manner.\end{abstract}
\maketitle

\section{Introduction}
Our goal is to employ geometric algebra (GA) tools to address the classical obstacle-avoidance problem.\cite{khatib,lavalle} Since obstacles can naturally be approximated by spheres, we adopt the framework of conformal geometric algebra (CGA), in which spheres are fundamental geometric objects. In addition, we use projective geometric algebra (PGA) and vector geometric algebra $\mathbb G_3$, subalgebras of CGA that provide complementary geometric tools for our analysis.

From this perspective, (GA) can be viewed as a natural extension of quaternion methods. Rather than describing only rotations, it provides a unified language for representing rotations, translations, spheres, lines, and other geometric entities within a single algebraic framework, \cite{perwas}. 
For recent engineering applications, you can refer to the overview articles \cite{hit,hit3}. 

Quaternions \(\mathbb{H}\) are widely utilized in robotics for representing rotations,\cite{corke,siciliano} as they provide a compact representation,  numerical stability, and prevent gimbal lock, \cite{S}.
Compared to Euler angles and rotation matrices, quaternions provide efficient interpolation and smooth orientation control in robotic motion planning. Their computational efficiency makes them particularly suitable for real-time robotic applications, including manipulator control and autonomous navigation, \cite{bloch}.

Conformal Geometric Algebra (CGA), extends the concept of quaternions by providing a unified framework for representing not only rotations, but also translations, points, lines, planes, and mainly spheres within a single algebraic structure, \cite{dl,dorst,hil1}.  This generalization simplifies the mathematical treatment of robotic kinematics, collision detection, and trajectory planning, \cite{hnvm,hhnv,binoc} especially in environments containing geometric obstacles.

To demonstrate and validate the proposed approach, numerical experiments will be performed using the UR5e robotic manipulator. The UR5e is a six-degree-of-freedom serial manipulator composed of six revolute joints and designed for medium-payload industrial applications.\cite{siciliano,corke} It has a reach of 850 mm, a payload capacity of 5 kg, and a repeatability of ±0.03 mm, making it suitable for a broad range of manipulation and assembly tasks. The manipulator kinematics are described by a serial chain of links with well-established geometric parameters, allowing accurate modeling and reproducible simulation studies. All numerical experiments presented in this work will be carried out as simulations in MATLAB using the Robotics System Toolbox, where the UR5e model is represented as a \texttt{rigidBodyTree} object imported from its URDF description, \cite{corke,RoboticsSystemToolbox}.

\section{Spheres and circles in conformal geometric algebra}
In conformal geometric algebra (CGA), geometric objects such as points, spheres, planes, and circles are represented as multivectors in a five-dimensional space with basis $\{ e_1,e_2,e_3,e_0,e_\infty \}$ satisfying
\(
e_0^2=e_\infty^2=0, \ e_0\cdot e_\infty=-1,
\) where $\{e_1,e_2,e_3\}$ is an orthonormal basis, i.e. $e_i^2=1,$ $i=1,\dots,3$. A Euclidean point \(x=x_1 e_1+x_2e_2+x_3e_3\in\mathbb{R}^3\) is embedded into CGA as a vector
\begin{align} \label{con}
C(x)=e_0 + x + \frac{1}{2}x^2 e_\infty .
\end{align}

In this algebra, we can identify two useful subalgebras: the algebra $\mathbb G_3$ and the projective geometric algebra (PGA). The algebra $\mathbb G_3$ is generated by the elements $\{ e_1, e_2, e_3\}$ and represents vectors (the conductors of a point). The PGA is generated by the elements $\{ e_0, e_1, e_2, e_3\}$ and model affine extension. Since we can also use its subalgebras within the CGA, we will do so when it is advantageous. 
For more details on the algebras $\mathbb G_3$ and PGA, we refer the reader to the books \cite{dl,pga,L}; for information on the relationship between the PGA subalgebra and the CGA algebra, see the paper \cite{pgacga}.

\begin{figure}[h!]
\centering
\begin{tikzpicture}[scale=1.15,>=Latex]

\def\R{1.2}

\colorlet{spherecol}{blue!12}
\colorlet{sphereedge}{blue!45!black}
\colorlet{horizoncol}{red!75!black}
\colorlet{raycol}{black!55}

\coordinate (C) at (0,0);
\coordinate (V) at (-2.6,-0.25);

\coordinate (T1) at (-0.45,-1.11);
\coordinate (T2) at (-0.65,1.01);

\fill[gray!20,opacity=0.35] (V) -- (T1) arc[start angle=-112,end angle=123,radius=\R] -- cycle;

\shade[ball color=spherecol,opacity=0.85] (C) circle (\R);
\draw[thick,sphereedge] (C) circle (\R);

\draw[sphereedge!50,dashed]
  (-\R,0) arc[start angle=180,end angle=360,x radius=\R,y radius=0.33];
\draw[sphereedge!65]
  (-\R,0) arc[start angle=180,end angle=0,x radius=\R,y radius=0.33];

\draw[raycol,thin] (V) -- (T1);
\draw[raycol,thin] (V) -- (T2);

\draw[raycol,dashed] (V) -- (C);

\draw[horizoncol,very thick]
  (T1) .. controls (-0.92,-0.25) and (-0.95,0.55) .. (T2);

\draw[horizoncol,dashed,very thick]
  (T1) .. controls (-0.30,-0.20) and (-0.35,0.55) .. (T2);

\fill (V) circle (0.035);
\fill (C) circle (0.025);
\fill[horizoncol] (T1) circle (0.025);
\fill[horizoncol] (T2) circle (0.025);

\node[left] at (V) {$V$};
\node[below right] at (C) {$C$};
\node[right] at (1.0,0.85) {$S$};
\node[horizoncol,left] at (-0.02,0.67) {$K$};

\node[raycol,below] at (-1.65,-0.85) {\scriptsize tangent ray};
\node[raycol,above] at (-1.65,0.72) {\scriptsize tangent ray};

\node[align=center,text width=2.5cm] at (1.85,-0.65)
{\scriptsize invisible side\\[-1mm]\scriptsize from $V$};

\end{tikzpicture}
\caption{Sphere $S$ observed from the viewpoint $V$. The curve $K$ denotes the boundary separating the visible and invisible parts of the sphere.}
\label{hor-sphere}
\end{figure}
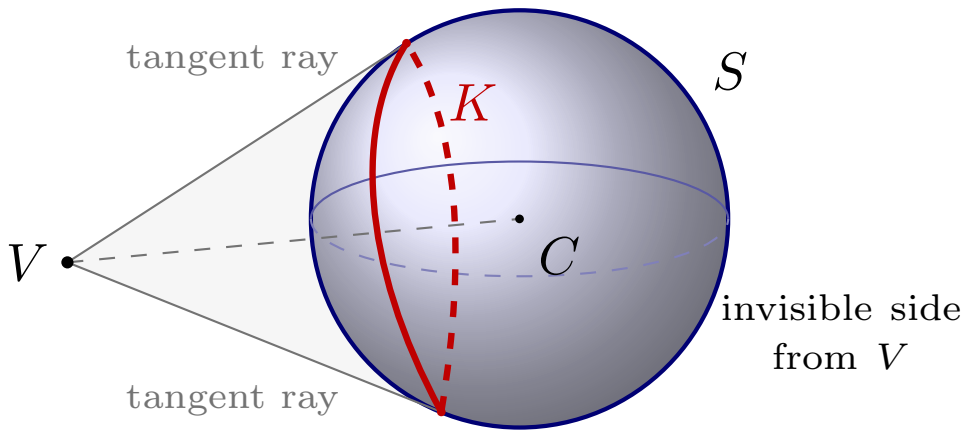

One of the fundamental properties of CGA is that the inner product of two conformal points directly encodes their Euclidean distance

\begin{equation*}
X \cdot Y = -\frac{1}{2}(x-y)^2 .
\end{equation*}
Thus, geometric distance relations can be expressed algebraically through the scalar product. Starting from the standard Euclidean equation of a sphere $
(x-c)^2 = r^2, $ where \(c\) is the center and \(r\) is the radius, we rewrite it as $(x-c)^2 - r^2 = 0$.
Using the conformal representation of the center
$
C(c)= e_0+c + \frac{1}{2}c^2 e_{\infty},
$ and the CGA distance relation
$ X \cdot C(c) = -\frac{1}{2}(x-c)^2 ,$
the sphere equation becomes $ 
-2X \cdot C(c) - r^2 = 0.$ Since every conformal point satisfies $X \cdot e_{\infty} = -1,$
 the radius term may be rewritten as
$ 
r^2 = -r^2 X \cdot e_{\infty} 
$
and substituting this expression gives
$
-2X \cdot C(c) + r^2 X \cdot e_{\infty} = 0. 
$ 
Dividing by \(-2\) yields
$ 
X \cdot C(c) - \frac{1}{2}r^2 X \cdot e_{\infty} = 0  
$ 
and factoring out \(X\) leads to
$
X \cdot \left( C(c) - \frac{1}{2}r^2 e_{\infty} \right)=0 .
$
Therefore, the IPNS (Inner Product Null Space, \cite{perwas}) representation of a sphere with center \(c\) and radius \(r\) is represented by an element 
\[
S = C(c) - \frac{1}{2} r^2 e_\infty .
\]
The circle $K$ visible on the sphere $S$ from a viewpoint \(V\) (the silhouette or horizon circle) consists of points \(X\) on the sphere for which the ray from \(V\) is tangent to the sphere, see Figure \ref{hor-sphere}.

In Conformal Geometric Algebra (CGA), the horizon seen by an observer from a viewpoint $V$ relative to a sphere $S$ (representing the Earth) is defined as the geometric intersection of two spheres. This "Horizon Example" is constructed by first calculating the squared distance $d^2$ from the viewpoint to the horizon using the inner product: $d^2 = -2(S \cdot P)$. Based on this distance, an auxiliary sphere $H$ is centered at $V$ with a radius $d$, which is expressed algebraically as $H = V + (S \cdot V)e_{\infty}$. The horizon itself is then represented as a circle $K$, computed through the outer product of the two spheres: $K = S \wedge H$. This formulation provides a compact, coordinate-free description of the horizon circle, demonstrating the efficiency of CGA for handling Euclidean intersections and primitives.

As an example, consider a unit sphere $(r=1)$  centered at the origin $c=(0,0,0)$ and a viewpoint located at $v=(0,0,3)$. Using the standard conformal \eqref{con}
the sphere and the viewpoint are represented in the Inner Product Null Space (IPNS) as
\begin{itemize}
\item {Sphere center:}
\(
C(c)=e_0,
\)
\item {Unit sphere:}
\(
S=C(c)-\frac{1}{2}r^2e_\infty
=e_0-\frac{1}{2}e_\infty,
\)
\item {Viewpoint:}
\(
C(v)=e_0+3e_3+\frac{9}{2}e_\infty.
\)
\end{itemize}

The horizon can be constructed directly as the intersection of the given sphere \(S\) with an auxiliary sphere centered at the viewpoint $V=C(v)$. First, the squared distance from the viewpoint to any point of the horizon is obtained from the inner product
\[
d^2=-2\bigl(S\cdot V\bigr)
=
-2\left(e_0-\frac{1}{2}e_\infty\right)
\cdot
\left(e_0+3e_3+\frac{9}{2}e_\infty\right)
=8.
\]
An auxiliary sphere $H$, centered at $V$ and having radius $d=\sqrt{8}$, is consequently represented by
\[H= V-\frac{1}{2}d^2e_\infty
=
V+\bigl(S\cdot V\bigr)e_\infty.
\]
Substituting the corresponding values gives
\[H= e_0+3e_3+\frac{9}{2}e_\infty-4e_\infty
=
e_0+3e_3+\frac{1}{2}e_\infty.
\]
The horizon is then obtained directly as the intersection of the original sphere \(S\) and the auxiliary sphere \(H\). In CGA, this intersection is represented by their outer product,
\begin{align*}
K=S\wedge H=
\left(e_0-\frac{1}{2}e_\infty\right)
\wedge
\left(e_0+3e_3+\frac{1}{2}e_\infty\right)
=
3e_0\wedge e_3
+
e_0\wedge e_\infty
+
\frac{3}{2}e_3\wedge e_\infty.
\end{align*}

The resulting bivector \(K\) represents the horizon circle, i.e., the set of points on the unit sphere at which the lines from the viewpoint are tangent to the sphere. In Euclidean coordinates, this circle lies in the plane \( z=\frac{1}{3} \),
which agrees with the classical geometric construction. Thus, the CGA formulation determines the horizon directly through a sphere--sphere intersection, without requiring the separating plane to be introduced explicitly.


\section{Sphere-Based Obstacle Representation}

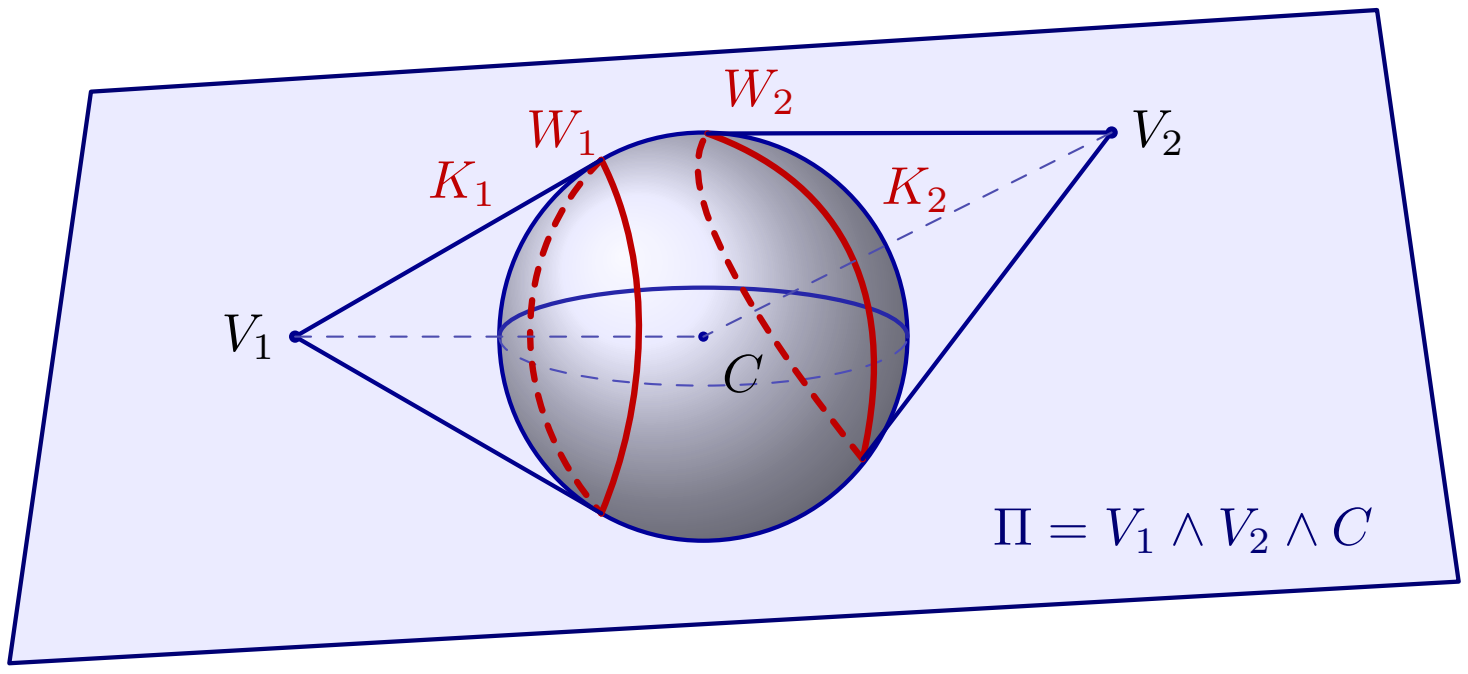
\begin{figure}[h!]
\centering
\begin{tikzpicture}[scale=1.35,>=Latex,line cap=round,line join=round]

  \colorlet{planecol}{blue!8}
  \colorlet{planeedge}{blue!45!black}
  \colorlet{sphereedge}{blue!60!black}
  \colorlet{raycol}{blue!55!black}
  \colorlet{circlecol}{red!75!black}

  \coordinate (A) at (-3.4,-1.6);
  \coordinate (B) at (-3.0,1.2);
  \coordinate (Ctop) at (3.3,1.6);
  \coordinate (D) at (3.7,-1.2);

  \fill[planecol] (A) -- (B) -- (Ctop) -- (D) -- cycle;
  \draw[planeedge,thick] (A) -- (B) -- (Ctop) -- (D) -- cycle;

  \coordinate (V1) at (-2.0,0.0);
  \coordinate (V2) at (2.0,1.0);

  \fill[raycol] (V1) circle (0.03);
  \fill[raycol] (V2) circle (0.03);

  \node[left] at (V1) {$V_1$};
  \node[right] at (V2) {$V_2$};

  \coordinate (O) at (0,0);
  \def\R{1.0}

  \shade[ball color=blue!10,opacity=0.9] (O) circle (\R);

  \draw[sphereedge,thick] (O) circle (\R);

  \draw[sphereedge!70,dashed] ($(O)+(-\R,0)$)
    arc[start angle=180,end angle=360,x radius=\R,y radius=0.24];
  \draw[sphereedge!85,thick] ($(O)+(-\R,0)$)
    arc[start angle=180,end angle=0,x radius=\R,y radius=0.24];

  \fill[sphereedge] (O) circle (0.025);
  \node[below right] at (O) {$C$};

  \coordinate (Ltop) at (-0.50, 0.866);
  \coordinate (Lbot) at (-0.50,-0.866);

  \draw[circlecol,very thick]
    (Lbot) .. controls (-0.28,-0.34) and (-0.23,0.34) .. (Ltop);

  \draw[circlecol,very thick,dashed]
    (Ltop) .. controls (-0.95,0.42) and (-0.98,-0.32) .. (Lbot);

  \node[circlecol,left] at (-0.92,0.75) {$K_1$};

  \coordinate (Rtop) at (0.02,0.995);
  \coordinate (Rbot) at (0.78,-0.60);

  \draw[circlecol,very thick]
    (Rtop) .. controls (0.62,0.78) and (0.98,0.28) .. (Rbot);

  \draw[circlecol,very thick,dashed]
    (Rbot) .. controls (-0.10,0.50) and (-0.08,0.86) .. (Rtop);

  \node[circlecol,right] at (0.78,0.72) {$K_2$};
  
  \node[circlecol,right] at (-0.96,1.0) {$W_1$};
  \node[circlecol,right] at (0.00,1.2) {$W_2$};

  \draw[raycol,thick] (V1) -- (Ltop);
  \draw[raycol,thick] (V1) -- (Lbot);

  \draw[raycol,thick] (V2) -- (Rtop);
  \draw[raycol,thick] (V2) -- (Rbot);

  \draw[raycol!70,dashed] (V1) -- (O);
  \draw[raycol!70,dashed] (V2) -- (O);

  \node[planeedge] at (2.35,-0.95) {$\Pi = V_1 \wedge V_2 \wedge C$};

\end{tikzpicture}
\caption{Two viewpoints $V_1$ and $V_2$ determine the plane $\Sigma$ together with the center $C$ of the sphere. The red curves $K_1$ and $K_2$ represent the corresponding circles separating visible and invisible parts of the sphere from the viewpoints $V_1$ and $V_2$, respectively.}
\label{obstacle}
\end{figure}

We seek a trajectory avoiding an obstacle and connecting two given points
$V_1$ and $V_2$. The general obstacle is approximated by a sphere chosen
so that the line through $V_1$ and $V_2$ intersects the sphere, see Figure \ref{obstacle}.
The trajectory is constructed in three parts. The first part is the line
segment from $V_1$ to the visibility sphere associated with $V_1$. The
third part is the line segment from the visibility sphere associated with
$V_2$ to the point $V_2$. The middle part connects the corresponding
visibility points of $V_1$ and $V_2$ by a curve on the sphere.
This spherical part (as a line part) of the trajectory can be naturally described in the framework of conformal geometric algebra (CGA), where the relevant circle or arc is obtained as the intersection of the sphere with an appropriate plane $\Pi$.
The horizon sphere can be described as 
\begin{align}
\label{hor}
C = S \wedge \left( V + (S \cdot V) e_{\infty} \right),
\end{align}
where $S$ denotes the sphere, $V$ is the viewpoint, and $e_{\infty}$ is the
ideal element.
We now choose a plane $\Pi$ in which the trajectory is required to lie.
The corresponding dual point is then computed as
\(
P_p = C \wedge \Pi .
\)
The required point is obtained from $P_p$ by
\[
W_{\pm} =
\frac{
\pm \sqrt{P_p \cdot P_p} +  P_p
}{
e_{\infty} \cdot P_p
}.
\]
We choose the point $W_+$; for the visibility sphere from $V_1$ we denote it by $W_1$, and for the visibility sphere from $V_2$ we denote it by $W_2$. The problem at hand can be solved using CGA in two ways; each has its own advantages and disadvantages, and we will examine both in more detail.

\subsection{The case 1.}
In general, we assume that the center \(C\) of the spherical obstacle  \(S\) is not contained in the line $\ell$ passing through \(V_1\) and \(V_2\). As a first approach, we project the \(C\) onto the line $\ell$ and replace the original obstacle by a sphere centered at the projected point. The corresponding motion on the sphere will then be generated by rotations. 

\begin{figure}[ht]
    \centering
    \begin{minipage}{0.48\textwidth}
        \centering
        \includegraphics[width=\textwidth]{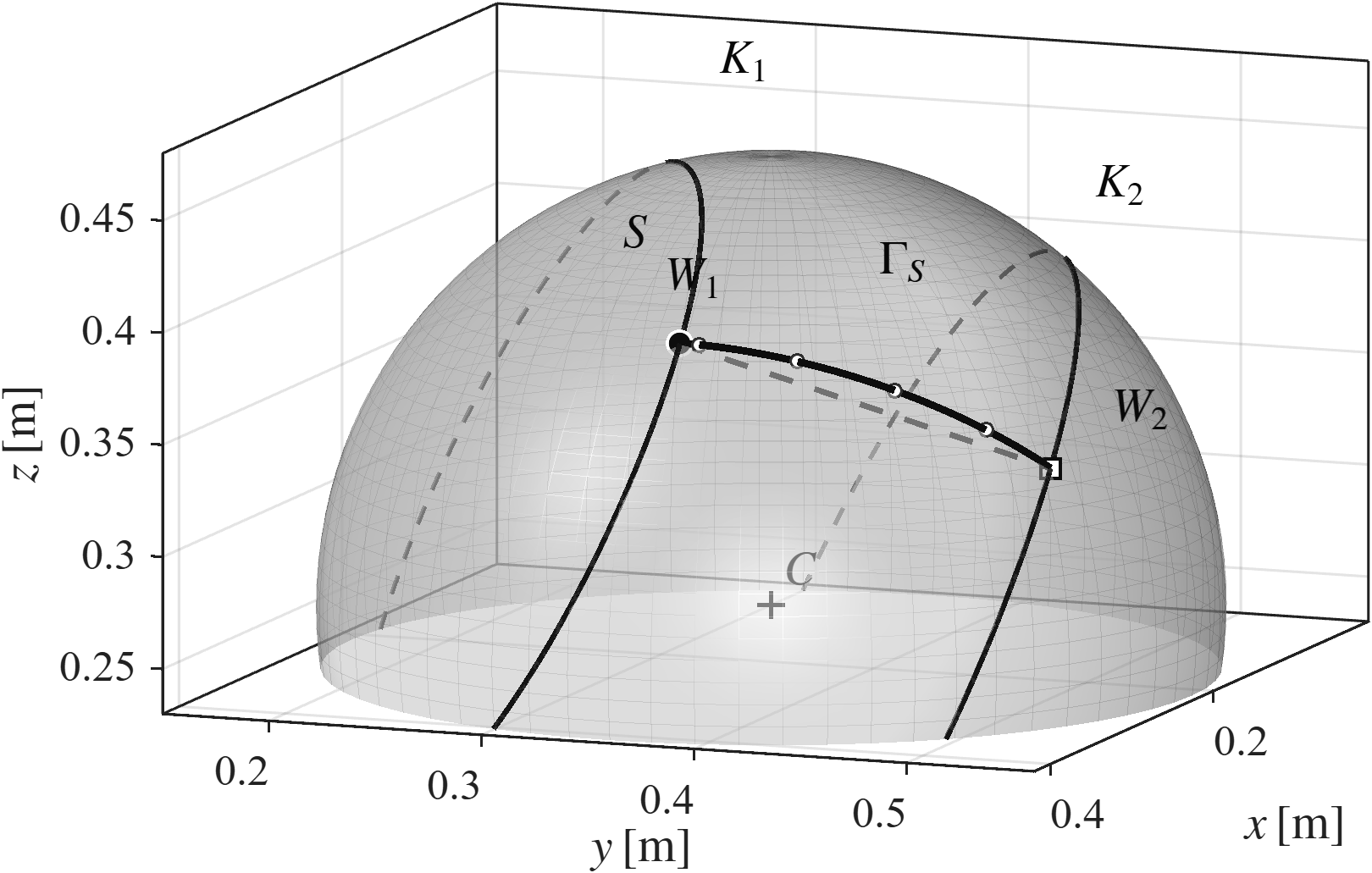}
        \caption*{Spherical trajectory between $W_1$ and $W_2$}
    \end{minipage}
    \hfill
    \begin{minipage}{0.48\textwidth}
        \centering
        \includegraphics[width=\textwidth]{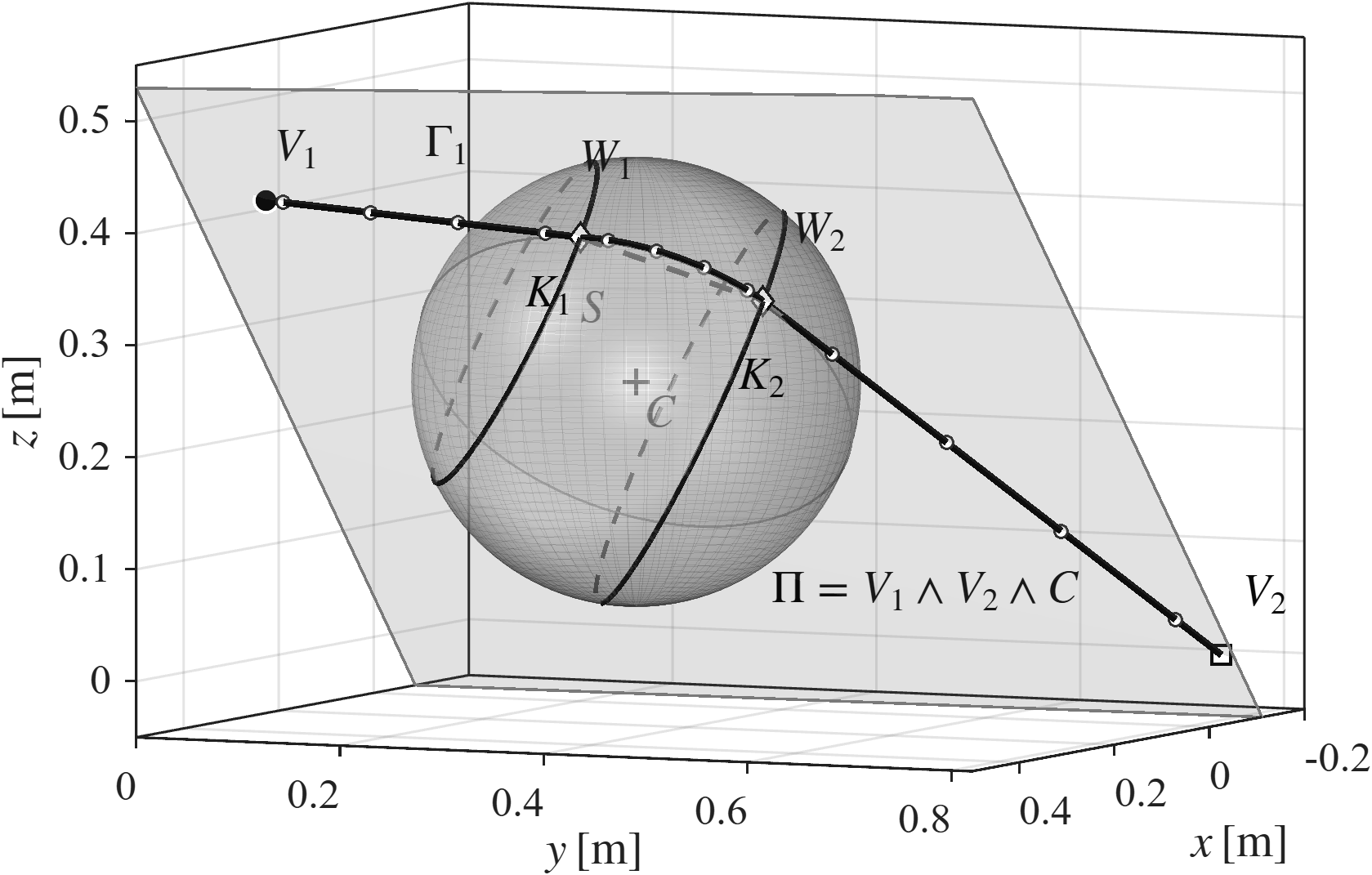}
        \caption*{Full trajectory between $V_1$ and $V_2$}
    \end{minipage}
    \caption{Trajectory based on Case 1..}
    \label{fig:traj}
\end{figure}

An arbitrary projected point on a line can be conveniently represented using projective geometric algebra (PGA), where points are represented by homogeneous vectors \( P(x) = e_0 + x\). We compute the projection of the point onto the line. The point can be rewritten from CGA to PGA in the form
\[
P(x) = \bigl( C(x) \cdot e_0 \bigr) e_{\infty} + C(x),
\]
because of \( 
\left(
e_0 + x + \frac{1}{2}x^2 e_{\infty}
\right)
\cdot e_0
=
-\frac{1}{2}x^2.
\)
The projection of the center $P(C)$ 
to the line 
\(
l = P(V_1) \wedge P(V_2)
\)
is computed, \cite{pga} as
\[ C_2 = \bigl( P(C) \cdot \ell \bigr) \ell.
\]
Now, when the sphere $S_2$ is centered on $C_2 \in l$, it is possible,
in order to find the trajectory, to take points \(
W_{1,2} \in S_2
\) and use rotations along the sphere $S_2$.
It is sufficient to generate only the $\mathbb {G} _3$ representation of the points $W_1$, which determines the coordinates. This can be done using the expresion
\[
x =P(x)-e_0= \bigl( C(x) \cdot e_0 \bigr) e_{\infty} + C(x) - e_0 .
\]
Then we use $\mathbb G_3$ as an algebra for constructing the rotor by expression, \cite{dl}
\[
R =
\frac{1 + W_2 W_1}
{\sqrt{1 + W_2 \cdot W_1}} .
\]
and from this rotor we can derive the angle of rotation
\( 
\alpha = \arccos \bigl( \langle R \rangle_0 \bigr),
\)
and the bivector of the rotation
\[
B =(\sin \alpha)^{-1}\langle R \rangle_2,
\]
where $\langle,\rangle_i$ means projection on grade $i$ element. 
If we choose the number of points $n$ that we want to generate, then we obtain the resulting rotor as
\[
R_n =
\exp\left( \frac{1}{2n} B \right).
\]
In the figure \ref{fig:traj}, we see an example of the resulting trajectory for a randomly chosen plane $\pi$. On the left, we see only the spherical part, and on the right, the entire trajectory. 

\subsection{The case 2.}
Another option is to find circles on the horizon \eqref{hor} and compute their middle circles using convex combinations of them, \cite{JoanLinear}. 
In the framework of Conformal Geometric Algebra (CGA), the convex or affine combination of two circles, $K_1$ and $K_2$, corresponds to the generation of a one-parameter family of circles. This construction is geometrically consistent and yields a family of intermediate circular objects, provided that the initial circles share a common point pair. In most planar configurations, this shared point pair is imaginary, yet it remains a well-defined algebraic constraint for the resulting family.
Geometrically, the circles produced by the linear combination $$\lambda K_1 + (1-\lambda) K_2$$ sweep out the surface of a common sphere, \cite{JoanLinear}. This sphere represents the join or geometric union of the two circles, denoted algebraically as $K_1 \vee  K_2$ (where $K_1 \vee  K_2=(K_1^* \wedge  K_2^*)^*$ ), and it inherently contains the common point pair through which all circles in the family pass. 
\begin{figure}[ht]
    \centering
    \begin{minipage}{0.47\textwidth}
        \centering
        \includegraphics[width=\textwidth]{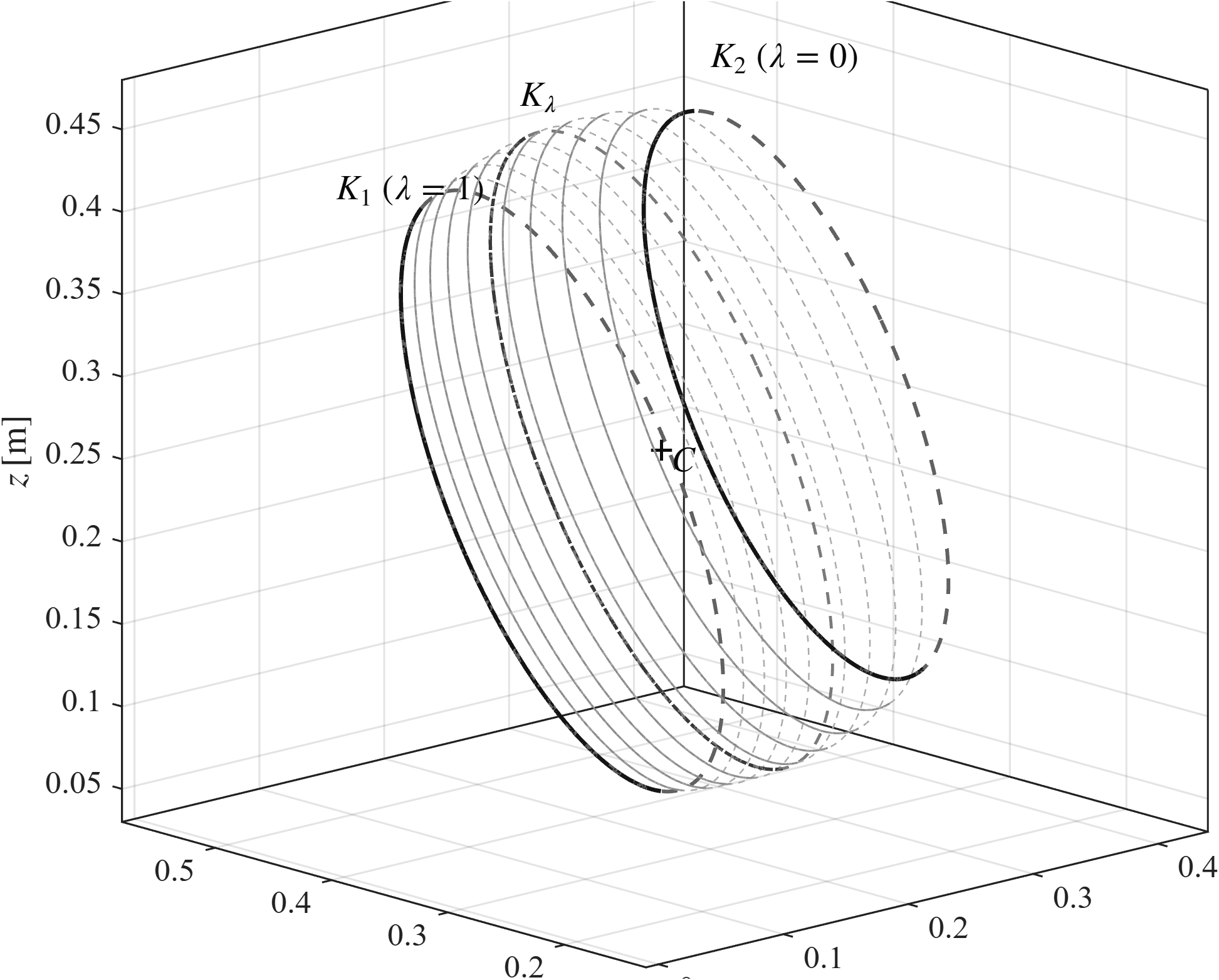}
        \caption*{{Affine combination of circles}}
    \end{minipage}
    \hfill
    \begin{minipage}{0.52\textwidth}
        \centering
        \includegraphics[width=\textwidth]{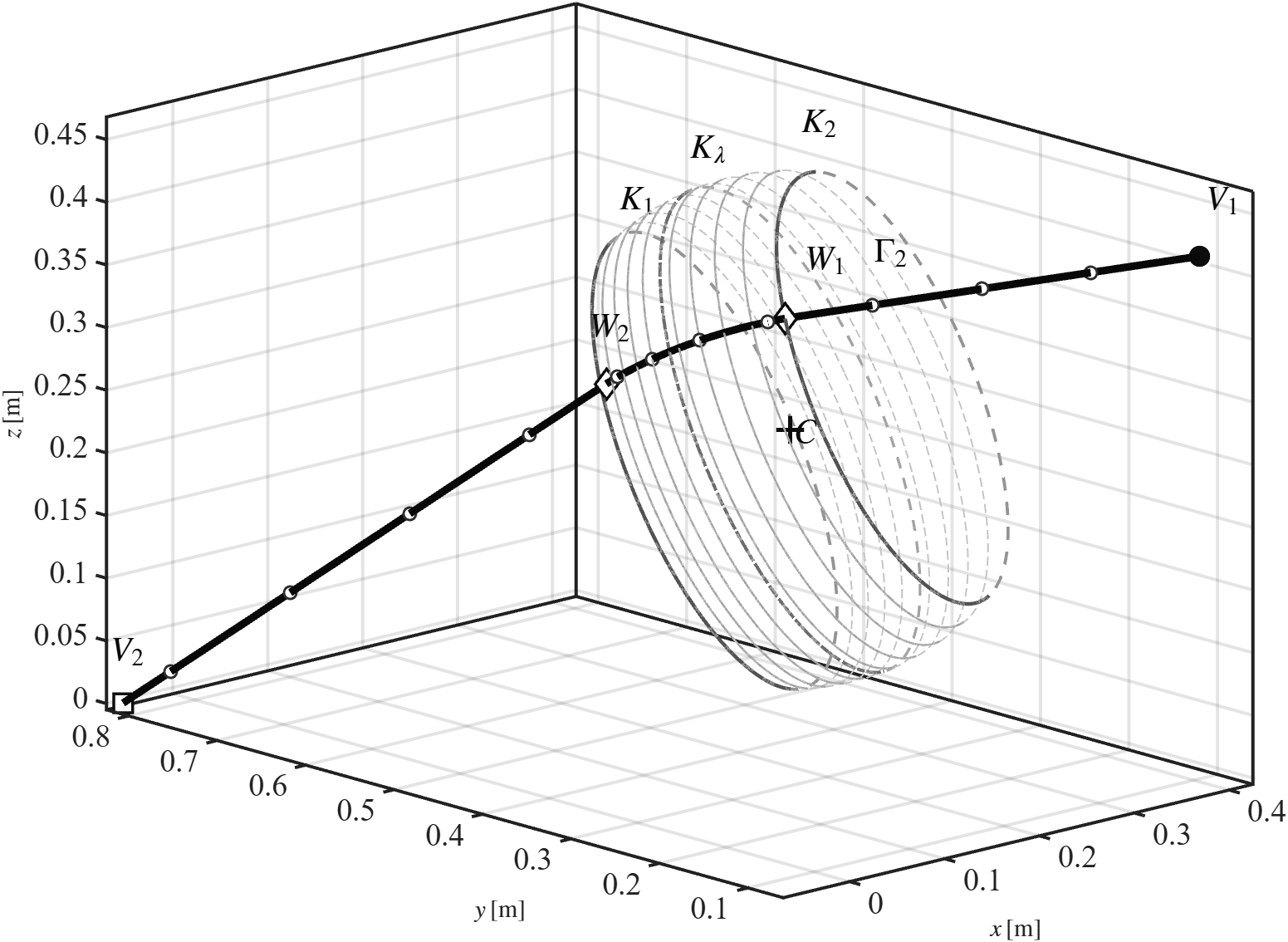}
        \caption*{Full trajectory between $V_1$ and $V_2$}
    \end{minipage}
    \caption{Trajectory}
    \label{fig:traj2}
\end{figure}
Although the combination is a linear operation on the blades within the representational space, the relationship between the affine parameter $\lambda$ and the resulting geometric arcs or angles is typically nonlinear. 
While these additive combinations transform covariantly and are structurally preserved under Euclidean transformations, they are frequently substituted by rotor-based interpolation in practical computational applications. Rotors derived from the generative elements allow for a more direct and intuitive interpretation of parameters as specific rotation angles or scaling factors. Consequently, although the affine combination provides a mathematically rigorous description of a circle family on a shared sphere, rotors are generally preferred for animating or interpolating transitions between circular primitives.
Figure \ref{fig:traj2} illustrates what a bundle of such intersections looks like (on the left) and what the resulting trajectory looks like (on the right). 

\subsection{Note on computational complexity}
In the previous two subsections, we discussed two methods for determining the resulting trajectory. In Method 1, we generated points on a sphere using a rotation multivector; in this step, we used PGA algebra. In Method 2, we worked with spheres and thus employed CGA algebra much more. 
Let's briefly summarize the advantages and disadvantages. 

\begin{figure}[ht]
    \centering

    \begin{subfigure}{0.9\textwidth}
        \centering
        \includegraphics[width=\textwidth]{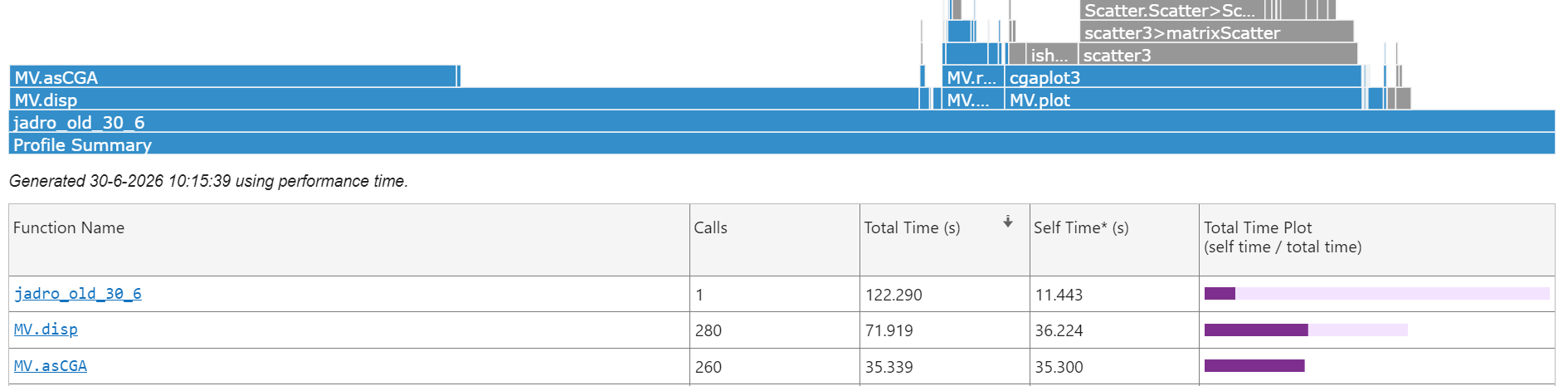}
        \caption{Method 1 based on rotations.}
        \label{fig:rotace}
    \end{subfigure}

    \vspace{0.4cm}

    \begin{subfigure}{0.9\textwidth}
        \centering
        \includegraphics[width=\textwidth]{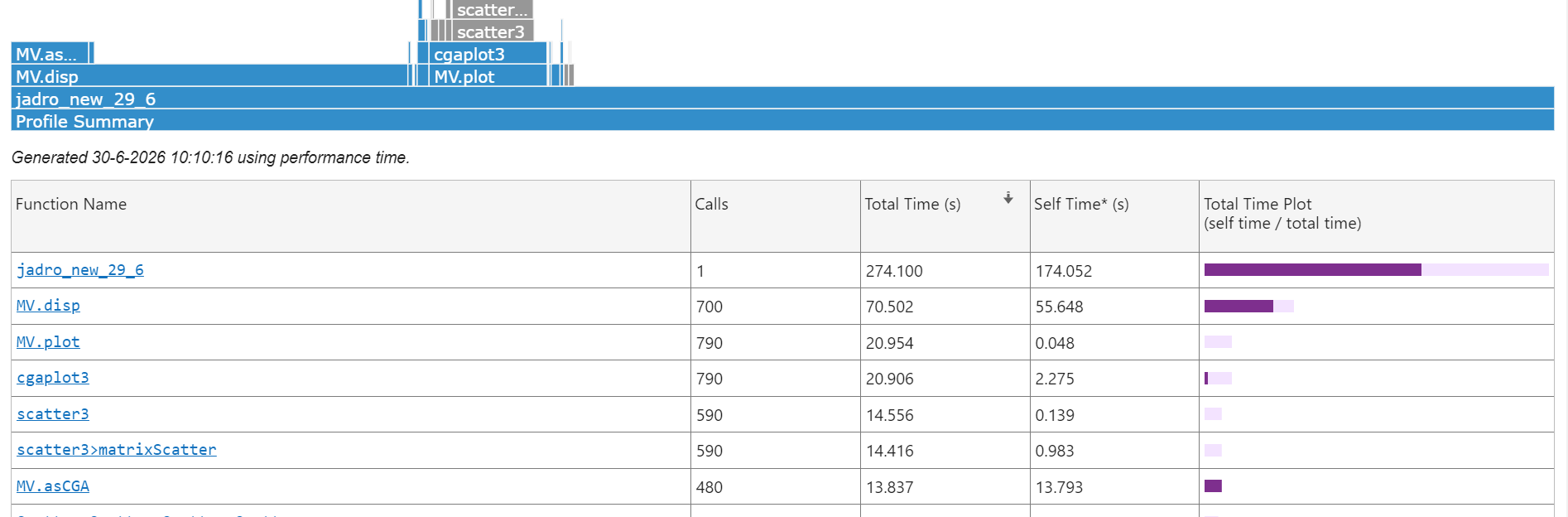}
        \caption{Method 2 based on circles.}
        \label{fig:kruhy}
    \end{subfigure}

    \caption{Matlab complexity.}
    \label{fig:obr6}
\end{figure}

First, we observe that Method 1 (122.290s) is faster than Method 2 (274.100s).
This is because Method 2 calls special CGA functions from the \texttt{MV.asCGA} package more frequently, as shown in the Figure 
\ref{fig:obr6}. On the other hand, to quickly identify the necessary rotors, we have to assume that the sphere's center lies on the line connecting points \( V_1 \) and \( V_2 \). However, this point does not represent the actual center of the obstacle, so the sphere we use to replace it must be larger.  The advantage of Method 2 is that we don't use rotors at all, so we can choose the sphere representing the obstacle in a way that allows us to navigate around the obstacles as closely as possible. 

It is notable that various approaches allocate differing amounts of computational capacity. However, we will not explore this in detail; it serves more as a consideration when selecting a specific implementation.
This is merely an illustrative numerical experiment, but its results correspond to reality as expected. Also, we are not addressing how differently the various packages that support working with CGA are implemented, as the choice of package can significantly affect the subsequent implementation.

\section{Energy analysis}
Our final goal is to find the trajectory that circumnavigates the obstacle in the most energy and time-efficient manner. For the selected manipulator, we choose a series of planes for the gripper’s trajectory, compute the corresponding points along the trajectory, and determine the required time and energy. 

We first determine the set of trajectories of the movement between points \( V_1 \) and \( V_2 \) with respect to a family of chosen planes. Next, we approximate the curve that represents the relationship between time and the chosen plane (which is represented by the angle of rotation relative to the axis \( \ell \)). We then identify the minimum of this curve. Similarly, we analyze the energy curve for the selected planes and identify its minimum.

In detail, we will use the line $\ell = V_1 \wedge V_2$ between points $V_1$ and $V_2$ as the axis of rotation and rotate the plane by a chosen angle about this axis, so we us the element
\begin{align} \label{rotor}
R = \cos \left(\frac{\pi}{n} \right)+ \sin \left(\frac{\pi}{n} \right) \frac{\ell}{\ell \cdot \ell}.
\end{align}
We then rotate the plane $$\Pi=V_1 \wedge V_2 \wedge C$$ defined by $V_1$ and $V_2$ and the center $C$ of the obstacle to receive a set of planes by the sandwich product
$$\Pi_n = R \ \Pi \ \tilde R.$$ 

\begin{figure}[ht]
    \centering
    \includegraphics[width=1.0\textwidth]{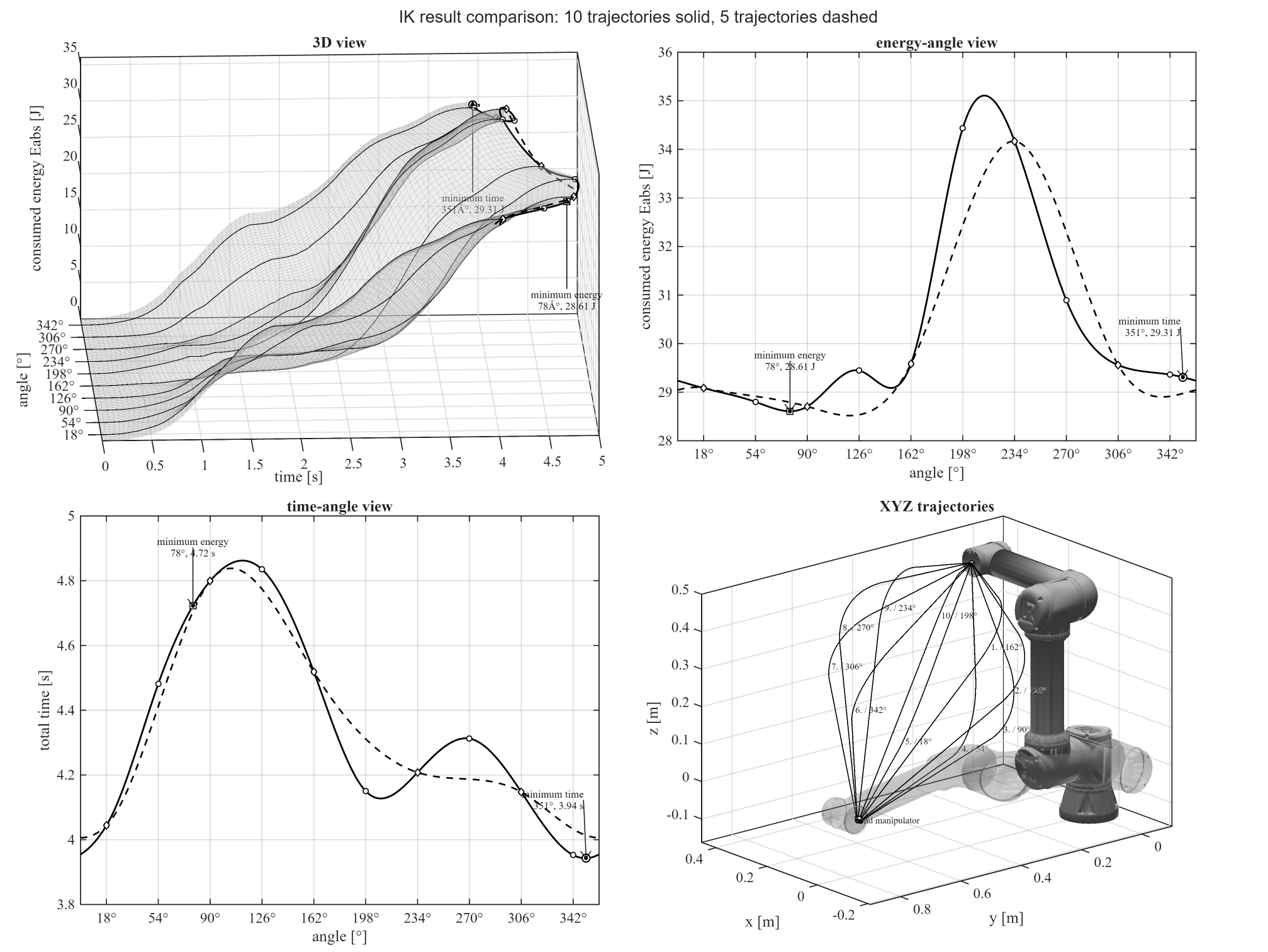}
    \caption{Optimal trajectories for selected planes}
    \label{fig:obr4}
\end{figure}

Note that another interesting question is how many planes are needed so that the found 
minima correspond to real-world requirements. In Figure \ref{fig:obr4}, we demonstrate our approach.  Again, using a numerical experiment, we compare the cases where we have 5 or 10 planes; thus, in expression \eqref{rotor}, we choose $n=5$ and $n=10$. In the subfigures at the top right and bottom left, we see that the minima (for $ n=5$ and $10$) are close together, so if we need to save computational time, we can choose fewer planes. In the subfigure at the top left, we see the approximate surface in which we are searching for the minima, and in the subfigure at the bottom right, we see the ten analyzed trajectories. 
In our numerical experiment, the optimal time trajectory is 351 degrees (3.94 s), and the trajectory with minimum energy is 78 degrees (28.61 J).

\section{Conclusion}
\begin{figure}[ht]
    \centering
    \includegraphics[width=0.45\textwidth]{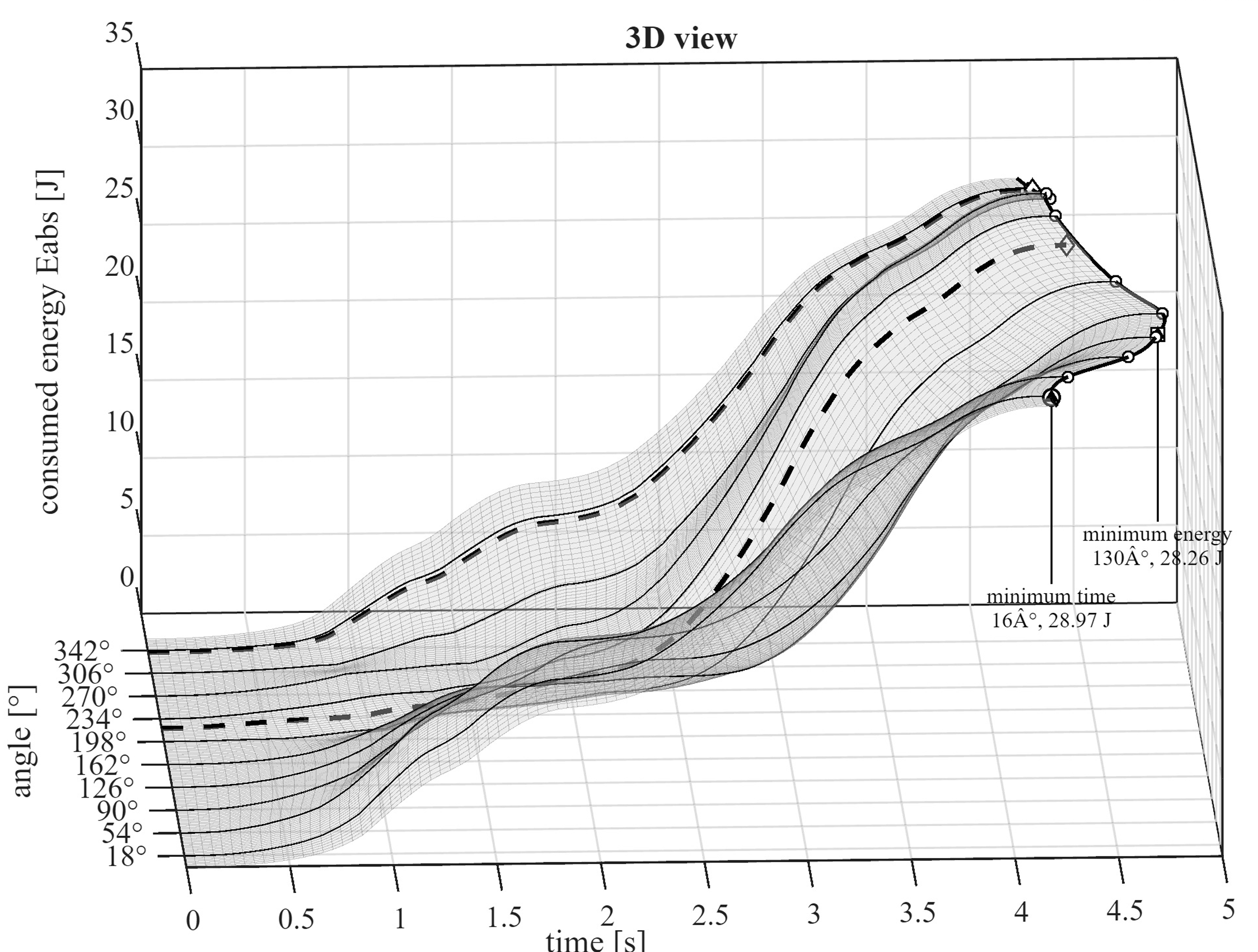}
    \includegraphics[width=0.5\textwidth]{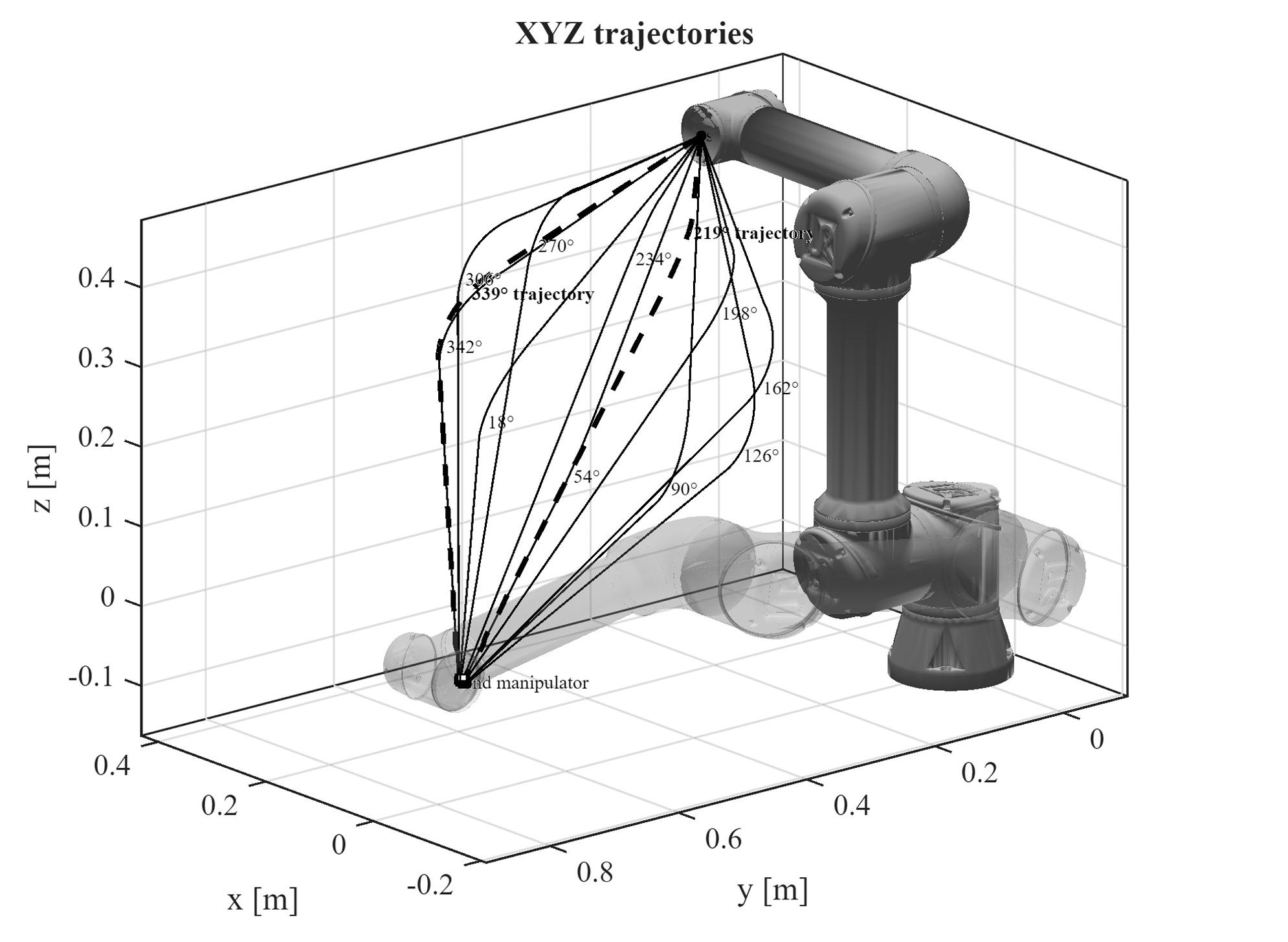}
    \caption{Optimal trajectory we choose}
    \label{fig:obr5a}
\end{figure}

\begin{figure}[ht]
    \centering
    \includegraphics[width=0.3\textwidth]{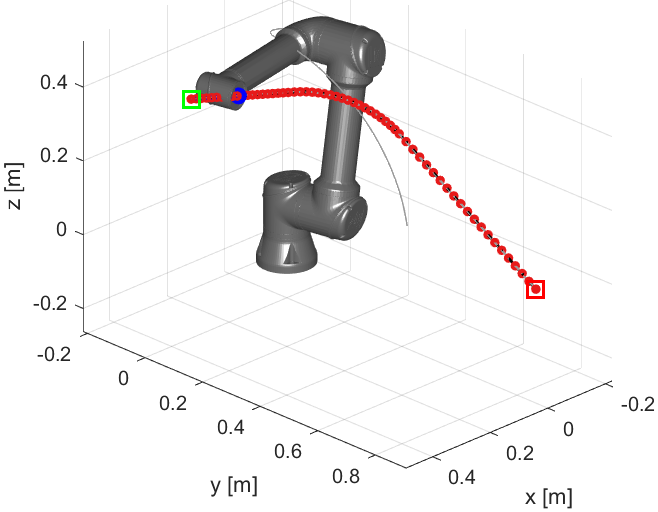}
    \includegraphics[width=0.3\textwidth]{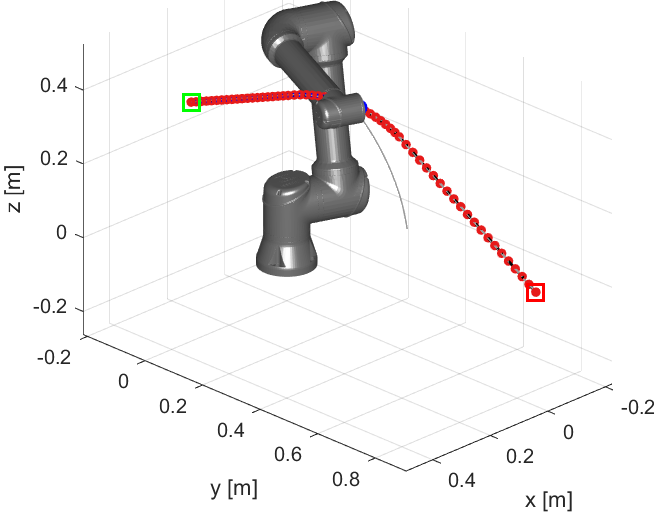}
    \includegraphics[width=0.3\textwidth]{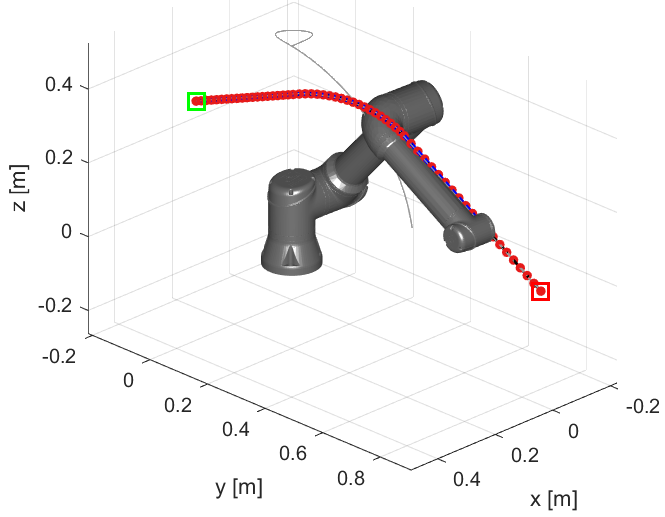}
    \includegraphics[width=0.3\textwidth]{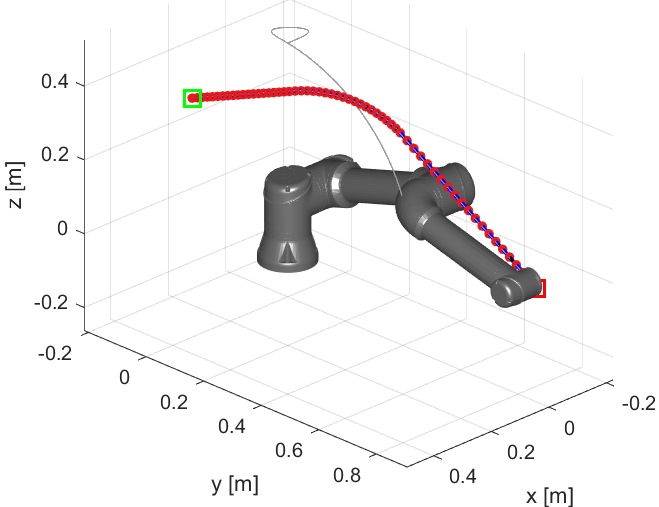}
    \includegraphics[width=0.3\textwidth]{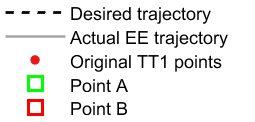}
    \includegraphics[width=0.3\textwidth]{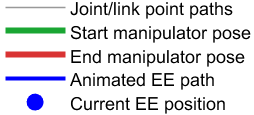}
    \caption{Optimal movement of UR5e manipulator}
    \label{fig:obr8} 
\end{figure}

\begin{figure}[ht]
    \centering{
    \includegraphics[width=1\textwidth]{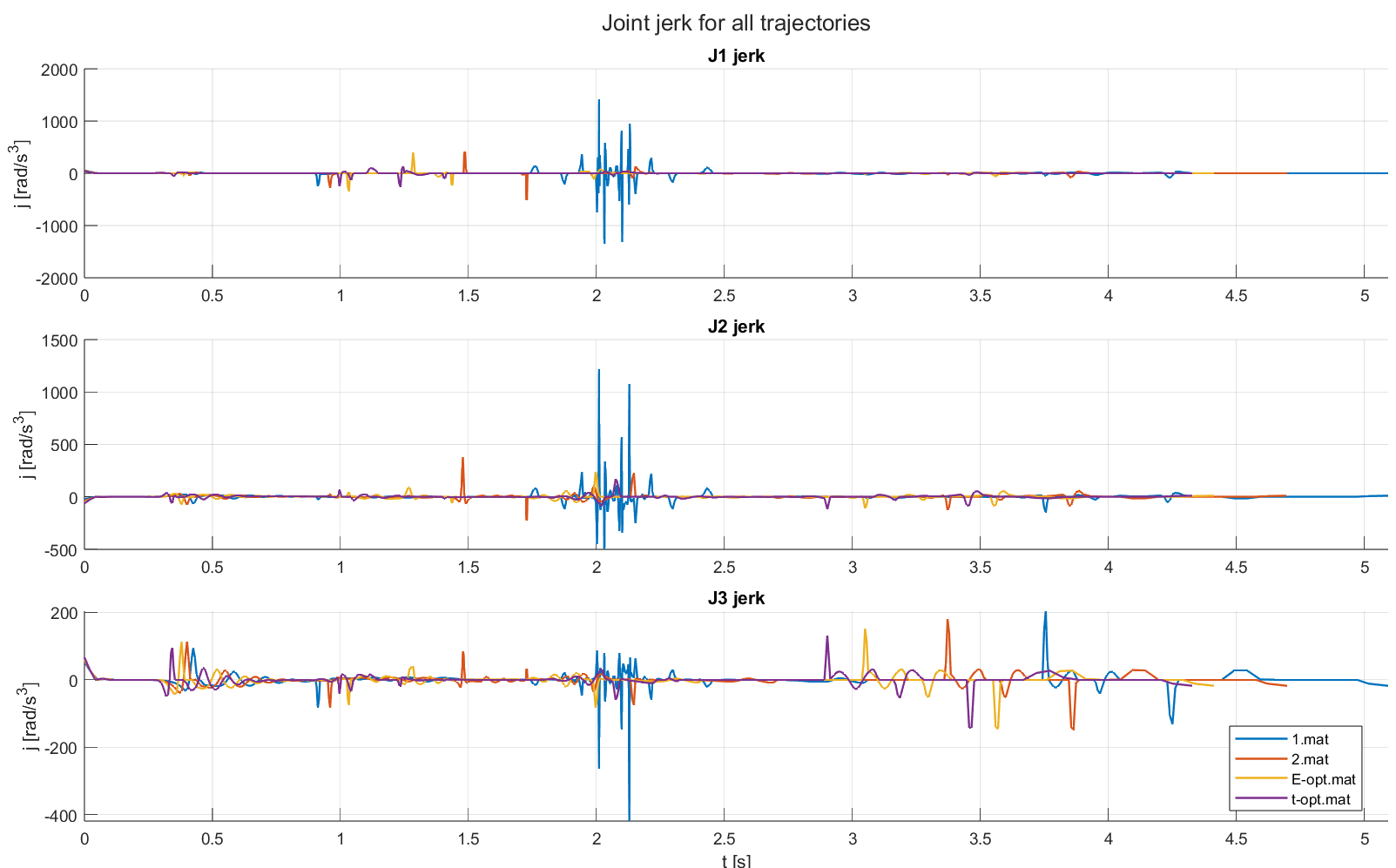}
    \includegraphics[width=0.9\textwidth]{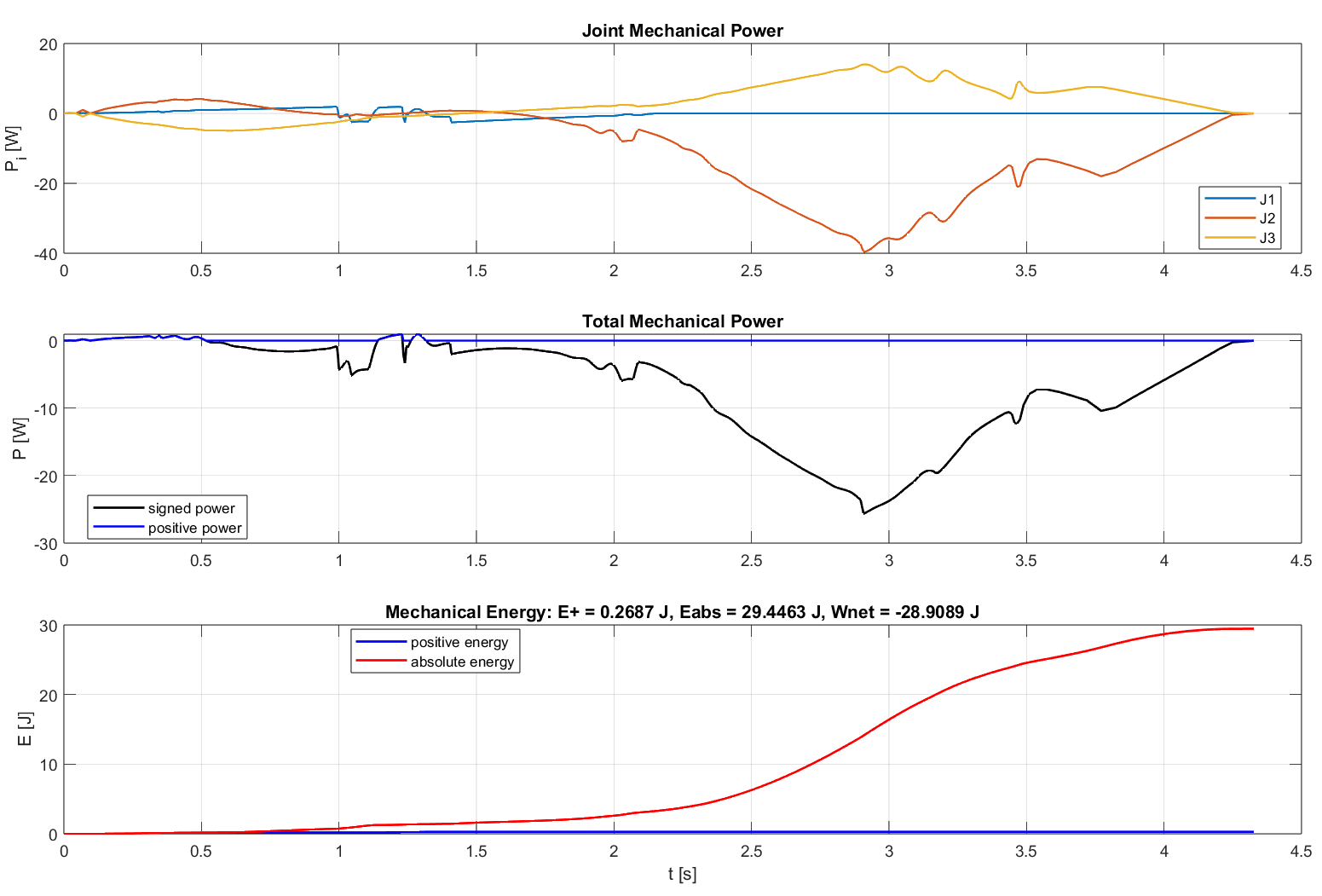}
    \caption{Joint analysis}
    \label{fig:obr7}}
\end{figure}

Our objective was to identify an energy-efficient trajectory that avoids an obstacle. Using geometric algebras (GA), we generated a set of candidate trajectories and assessed their energy requirements via simulations. We identified a minimum point in the approximation of the relationship between the plane of motion and the energy cost for each trajectory. We can now examine this minimum in greater detail. In Figure \ref{fig:obr5a}, we present the optimal strategy we selected for navigating around the obstacle.
In Figure \ref{fig:obr8}, we can see frames from the animation of the resulting motion, and in Figure \ref{fig:obr7}, we can see how the selected motion manifests itself in the individual joints. 

The proposed trajectory represents a sensible path for the manipulator. It is important to note that this is essentially a multi-criteria analysis, and we are simply suggesting possible directions for future work. At the end of the article (see Appendix \ref{a1}), we provide the source code for the genetic algorithm calculations.

\section{Acknowledgements} 
The first two authors were supported by the project FSI-S-26-9006. The third author was supported by project VUT FSI-S-26-8958.  

{\bf CRediT authorship contribution statement}
Jaroslav Hrdina: Writing, Supervision, Methodology. 
Martin Appel, Robert Grepl:  Writing, Validation, Programming,

{\bf Declaration of competing interest}
The authors declare that they have no known competing financial interests or personal relationships that could have appeared to influence the work reported in this paper.

\appendix 

\section{GA Implementations in Matlab}
\label{a1}
 The geometric algebra calculations were conducted in the MATLAB environment using the SUGAR (Symbolic and User-friendly Geometric Algebra Routines) package, \cite{SUGAR}. This package offers an effective way to visualize individual geometric objects. During the calculation process, one can visually assess the geometric aspects of the problem, which helps to prevent fundamental errors. In this appendix, we aim to demonstrate the advantages of geometric algebras through our example. Additionally, we will provide the source code for our application.

\begin{lstlisting}[caption={CGA inicialisation},
label=jedna]
clear all;
CGA(3)
\end{lstlisting}

\begin{figure}[htbp]
    \centering
\includegraphics[width=0.4\textwidth]{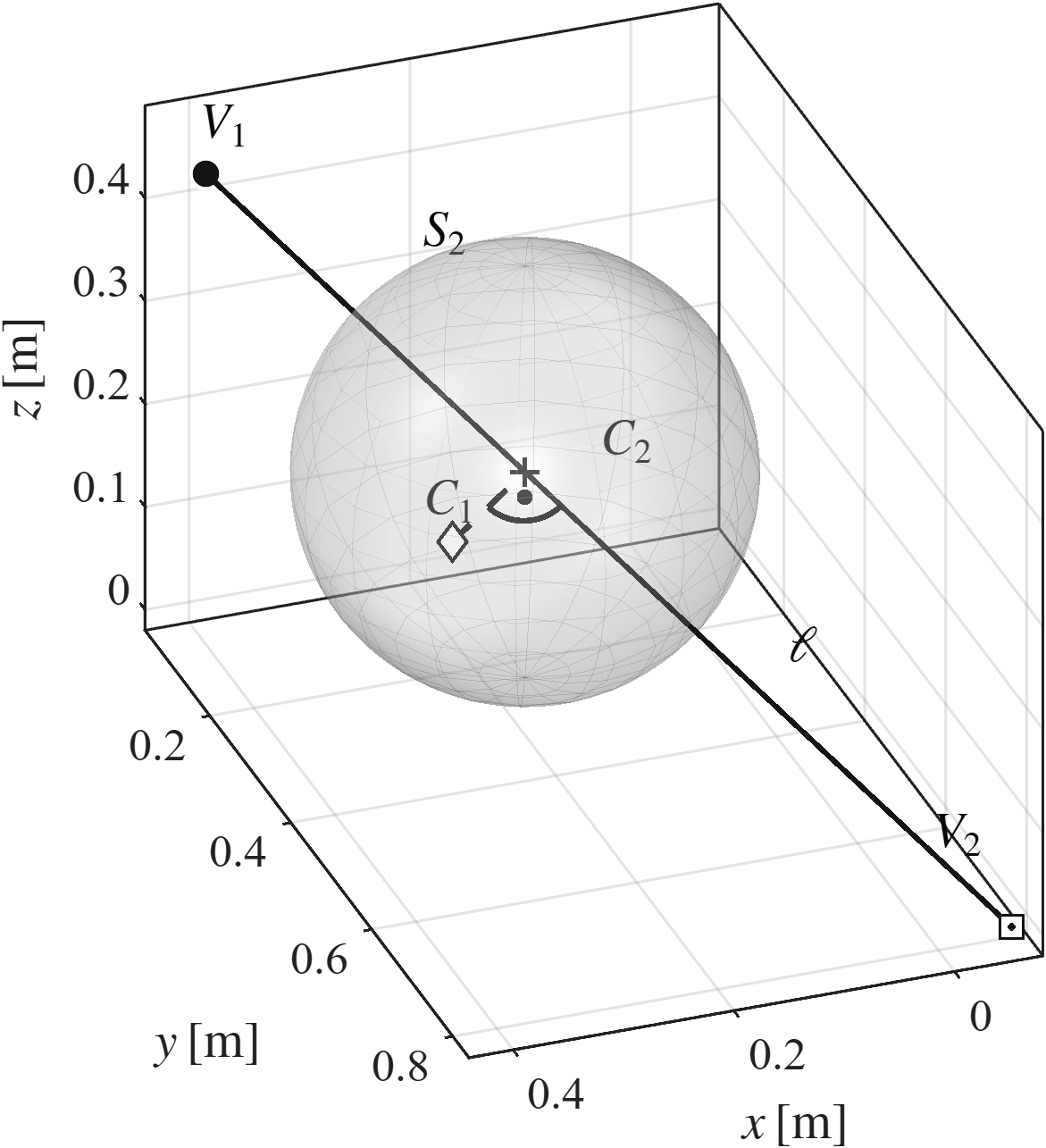}
\includegraphics[width=0.5\textwidth]{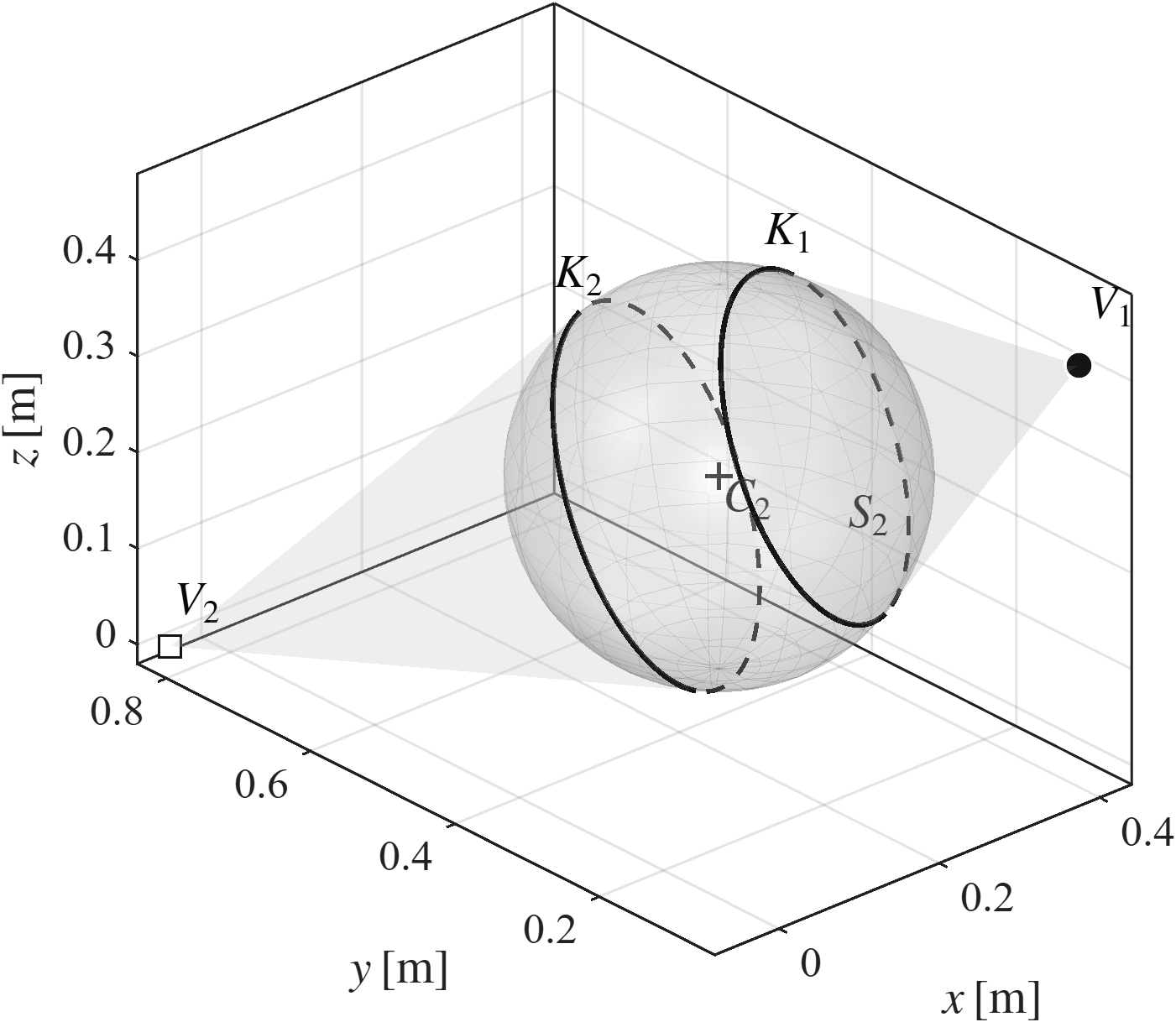}
  \caption{ obstacle and Circles on horizonts.}
    \label{fig:obrazek1}
\end{figure}

After inicialisation in Listing \ref{jedna}, in Listing \ref{dva} the start point ($V_1$) and the end point ($V_2$) are defined, and the line segment ($LL$) connecting them is constructed. The center of the obstacle ($kc_2$) is projected onto this line segment, resulting in the center of a sphere ($S_1$) situated between $V_1$ and $V_2$. The sphere $S_1$ is subsequently used as a geometric representation of the obstacle, see Figure \ref{fig:obrazek1} left.

\begin{lstlisting}[caption={Obstacle},
label=dva]
v1= 0.3922*e1+ 0.0600*e2+ 0.4250*e3  % start
v2=-0.0600*e1+ 0.8172*e2+ 0.0000*e3 % final
V1=push(v1) % CGA start
V2=push(v2) % CGA final
v=v2-v1 
vn=v/sqrt(grade(v*v,0)) % directional vector
L=(n0+v1).^(vn) 
Ln=-L/(sqrt(-L.*L))
kc2= 0.2861*e1+ 0.3786*e2+ 0.2125*e3 % center of obstacle 
A=((n0+kc2).*(Ln)).*Ln  % PGA projection
kc=-A/(ni.*A)-n0  % G3 projection
Kc=push(kc) % CGA projection
r = 0.2; % radius
S1 = Kc - 0.5*r^2*ni; % obstacle sphere
\end{lstlisting}

In Listing~\ref{tri}, the circles $C1I$ and $C1O$ on the horizon are generated using the expression defined in Equation~\eqref{hor}. The resulting circles are shown in Figure~\ref{fig:obrazek1} right.

\begin{lstlisting}[caption={Circles on horizonts},
label=tri]
C1I=S1.^(V1+(S1.*V1)*ni);
C1O=S1.^(V2+(S1.*V2)*ni);
\end{lstlisting}

\begin{figure}[htbp]
    \centering
\includegraphics[width=0.45\textwidth]{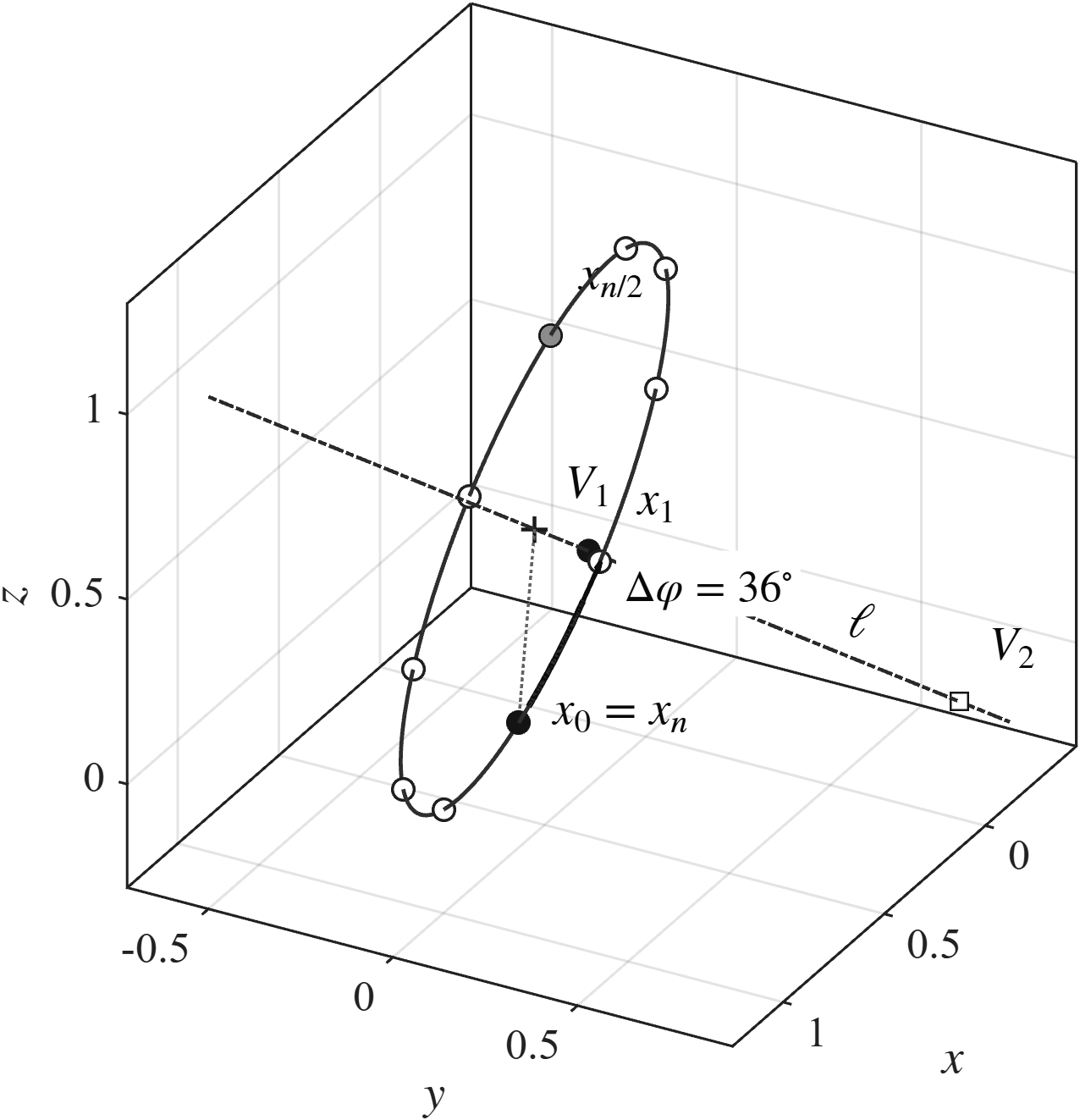}
\includegraphics[width=0.45\textwidth]{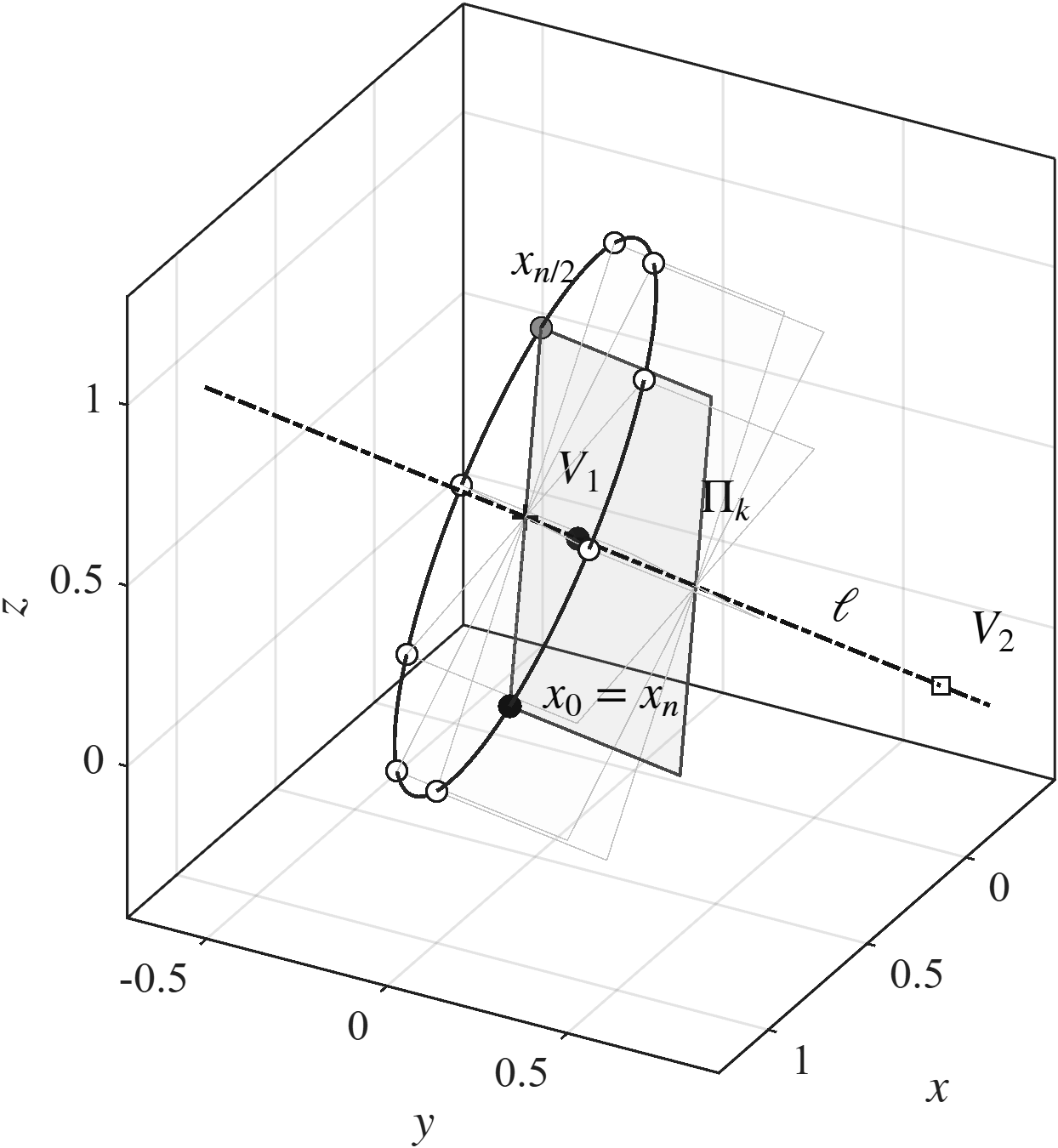}
  \caption{Rotors}
    \label{fig:obrazek3}
\end{figure}

In Listing~\ref{ctyri}, a set of rotations about the line connecting points $V_1$ and $V_2$ is generated. Figure~\ref{fig:obrazek3} left illustrates the application of these rotations to a sample point, serving as a verification of the rotation procedure.

\begin{lstlisting}[caption={Rotors},
label=ctyri]
LL=(V1.^V2.^ni) % line between V1 and V2
LLd=LL.dual()
LLdd=LLd/(sqrt(-LLd.*LLd))
for r = 1:num+1 % set of "num" rotors around LL 
Rot(r)=cos(r*pi/(num))+sin(r*pi/(num))*LLdd;
Rott(r)=cos(r*pi/(num))-sin(r*pi/(num))*LLdd;
end
\end{lstlisting}

In Listing~\ref{pet}, the initial plane used to guide the manipulator is selected as the plane passing through the original center of the obstacle. Subsequently, this plane is rotated around the sphere by an angle of $\pi/9$, as shown in Figure~\ref{fig:obrazek3} right.

\begin{lstlisting}[caption={Planes},
label=pet]
PLO11=(V1.^Kc2.^V2.^ni) % the inicial plane
PLO1(1)=PLO11.dual()
for r = 2:pocet % rotated planes
RRRR=Rot(r)*(V1.^Kc2.^V2.^ni)*Rott(r)
PLO1(r)=grade(RRRR.dual(),1)
end
\end{lstlisting}

In Listing~\ref{popa}, for the corresponding plane $PP1d$, we obtain the double point $NO$. By projecting it onto the individual points, we obtain points $W_1$ and $\tilde W_1$  on the horizon for $V_1$, and points $W_2$ and $\tilde W_2$ on the horizon for $V_2$.

\begin{figure}
\begin{lstlisting}[caption={Point pairs},
label=popa]
NO=grade((ni.*PP1d)^2,0)
W1=grade((sqrt(al*PP1d.*PP1d)+PP1d)*(ni.*PP1d)/NO,1);
WW1=grade((-sqrt(al*PP1d.*PP1d)+PP1d)*(ni.*PP1d)/NO,1);
NO2=grade((ni.*PP2d)^2,0)
W2=grade((sqrt(al*PP2d.*PP2d)+PP2d)*((ni.*PP2d)/NO2),1);
WW2=grade((-sqrt(al*PP2d.*PP2d)+PP2d)*((ni.*PP2d)/NO2),1);
\end{lstlisting}
\end{figure}

\begin{figure}[htbp]
    \centering
\includegraphics[width=0.5\textwidth]{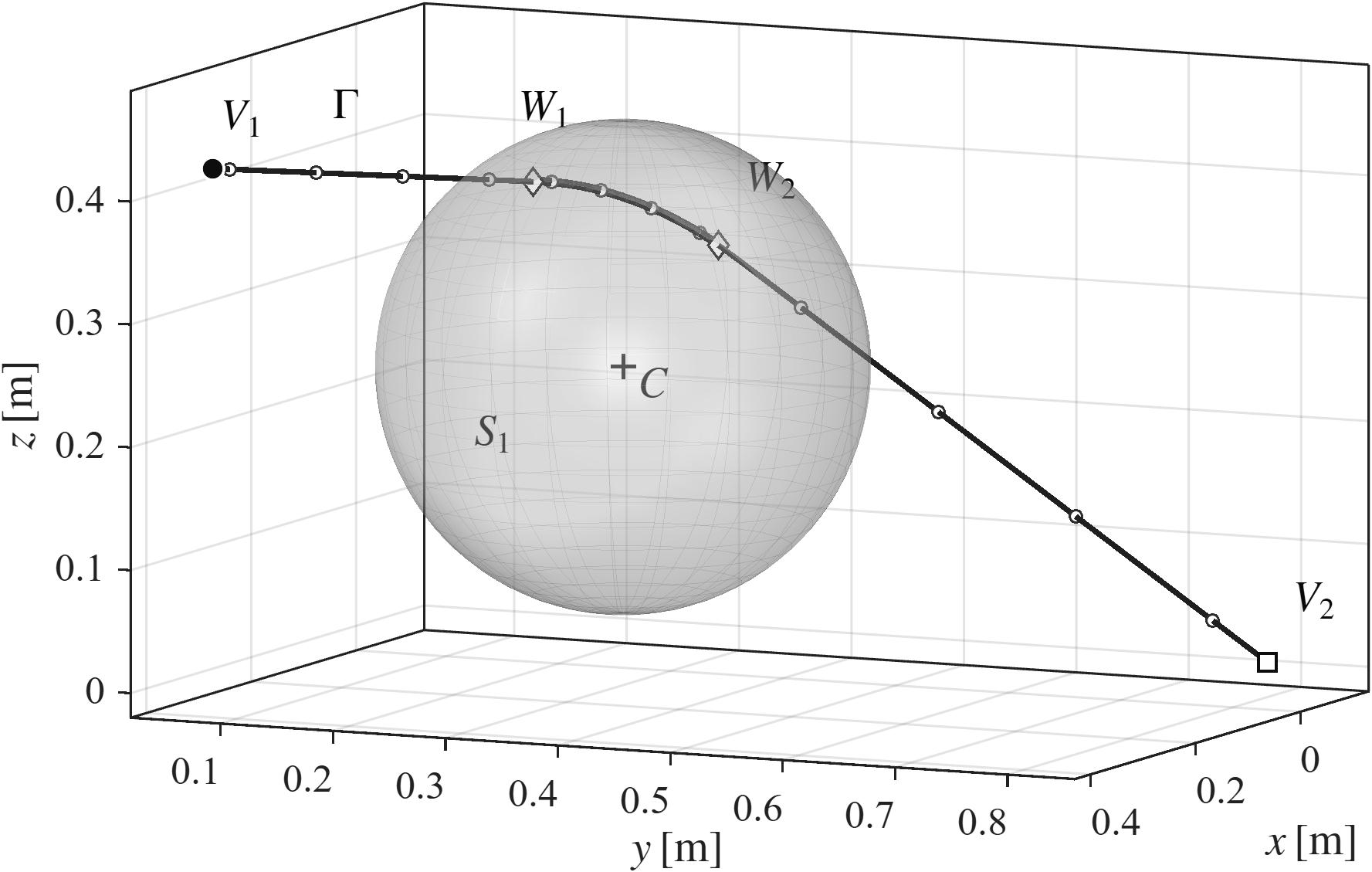}
\includegraphics[width=0.45\textwidth]{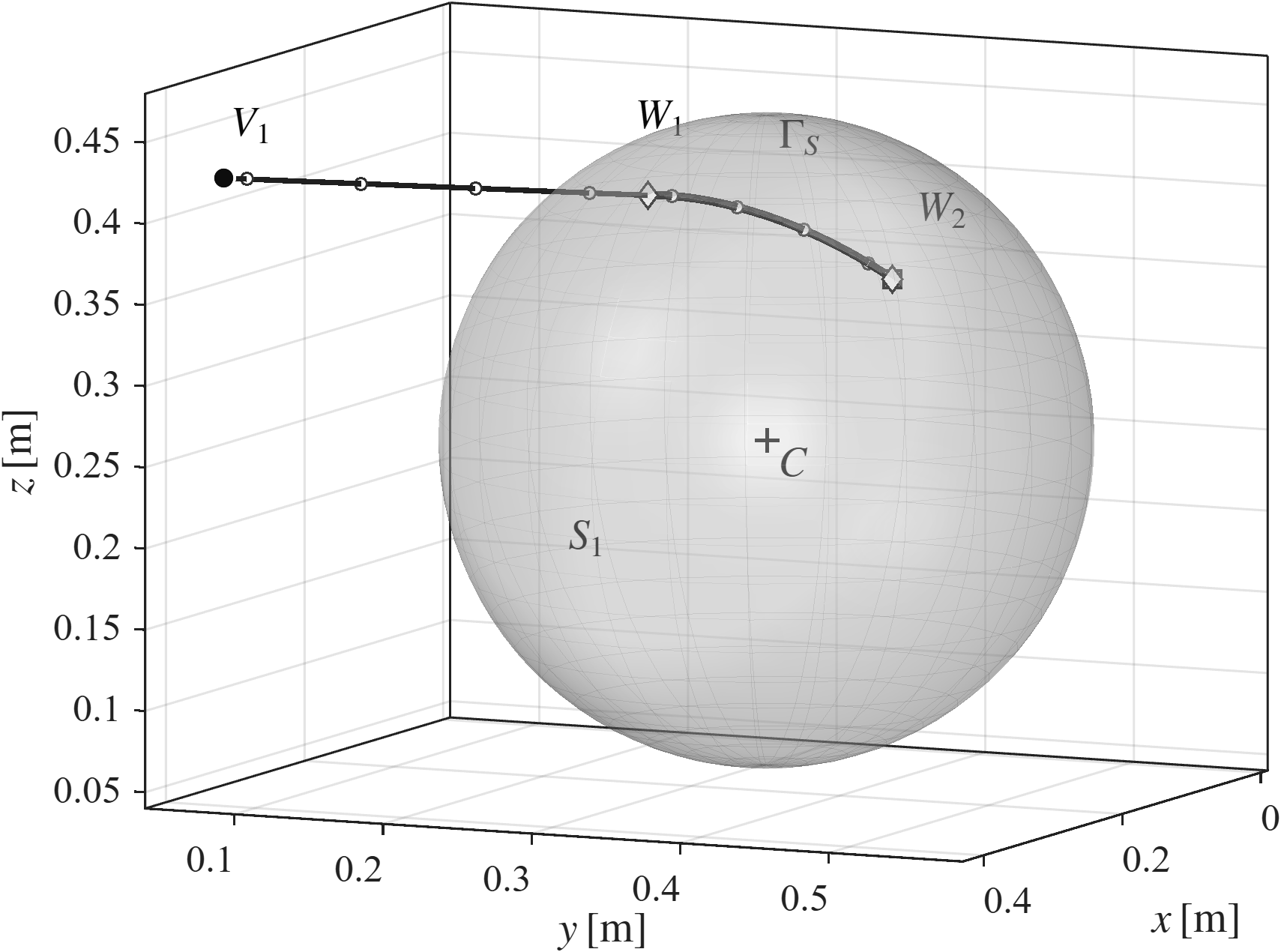}
  \caption{Trajectory}
    \label{fig:obrazek5}
\end{figure}

Finally, we present an example showing how W1 and V1 can be used to construct a translator representing motion along the horizon of the sphere. Subsequently, using W1 and W2, we construct a rotation that realizes motion on the sphere. In this way, we obtain a segment of the analyzed trajectory, as illustrated in Figure~\ref{fig:obrazek5} left.

\begin{lstlisting}[caption={Trajectories in line},
label=traj]
f1=-(W1+(W1.*n0)*ni)-n0 % G3 representation of point W1
T1=1-1/40*(f1-v1)*ni % translators
for r = 2:20
VV1(r)=grade(T1*VV1(r-1)*~T1,1);
end
\end{lstlisting}

\begin{lstlisting}[caption={Rotations on sphere},
label=traj2]
f2=-W2-n0 + (-W2.*n0)*ni  % G3 representation of point W2
na1=-F1-Kc+(n0.*(-F1-Kc))*ni
nb1=-G2-Kc +(n0.*(-G2-Kc))*ni
na=sqrt(na1.*na1)
nb=sqrt(nb1.*nb1)
a1=na1/na
b1=nb1/nb
Ro21=(1+b1*a1)/sqrt(2*(1+a1.*b1)) % rotor between W1 and W2 
nor1=sin(acos(grade(Ro21,0) )) % angle
RR1=Ro21-grade(Ro21,0) 
RRR1=RR1/nor1 % axis
Ro1=cos(acos(grade(Ro21,0)  )/20) + sin(acos(grade(Ro21,0)  )/20)*RRR1
T=1-1/2*kc*ni
Vo1=T*Ro1*~T % final  rotor 
for r = 21:40
VV1(r)=grade(Vo1*VV1(r-1) *~Vo1,1);
end;
\end{lstlisting}

In Listing \ref{traj}, you can see how a specific part of a trajectory is constructed. In Listing \ref{traj2}, you can observe how motion along a sphere is achieved through rotation. The complete trajectory can then be constructed in the same manner, as shown in Figure~\ref{fig:obrazek5} right.

\end{document}